\documentclass[11pt]{article}
\usepackage[T1]{fontenc}
\usepackage{lmodern}
\usepackage{verbatim}
\usepackage{enumitem}
\usepackage{amsmath,amssymb,amsthm}
\usepackage[margin=1in]{geometry}
\usepackage[colorlinks=true,linkcolor=blue,citecolor=blue,urlcolor=blue]{hyperref}
\allowdisplaybreaks
\hypersetup{pdftitle={Twisted Regularity and Cofiniteness for Vertex Operator Algebras},pdfauthor={Jianzhi Han}}
\newtheorem{theorem}{Theorem}[section]
\newtheorem{proposition}[theorem]{Proposition}
\newtheorem{lemma}[theorem]{Lemma}
\newtheorem{corollary}[theorem]{Corollary}
\theoremstyle{definition}
\newtheorem{definition}[theorem]{Definition}
\newtheorem{example}[theorem]{Example}
\newtheorem*{conjecture}{Conjecture}
\newtheorem{remark}[theorem]{Remark}
\newcommand{\C}{\mathbb C}
\newcommand{\id}{\operatorname{Id}}
\newcommand{\Z}{\mathbb Z}
\newcommand{\one}{\mathbf1}
\newcommand{\wt}{\operatorname{wt}}
\newcommand{\Span}{\operatorname{span}_{\C}}
\newcommand{\End}{\operatorname{End}}
\newcommand{\Aut}{\operatorname{Aut}}
\newcommand{\Om}{\Omega}
\title{Twisted Regularity and Cofiniteness for Vertex Operator Algebras}

\author{%
  Jianzhi Han and Yang Shen\\[0.6em]
  \parbox{0.90\textwidth}{\centering\small
    School of Mathematical Sciences\\
    Key Laboratory of Intelligent Computing and Applications\\
    (Ministry of Education), Tongji University\\
    Shanghai 200092, China\\[0.3em]
    E-mail: {\texttt{jzhan@tongji.edu.cn; 2411837@tongji.edu.cn}}%
  }%
}
\date{}
\begin{document}
\maketitle
\begin{abstract}
Let $V$ be a vertex operator algebra and $g$ an automorphism of
finite order $T$. We prove that
$g$-regularity implies $C_n$-cofiniteness of every ordinary
$g^{-1}$-twisted module for every integer $n\ge2$. We establish difference-one
spanning theorems for lower bounded compatibly graded twisted
modules and for cyclic weak twisted modules over $C_2$-cofinite
vertex operator algebras, obtaining $C_n$-cofiniteness for all
finitely generated weak twisted modules. Using graded covers,
we show that complete reducibility of all weak $g$-twisted modules
is equivalent to that of all $\frac1T\mathbb Z$-graded weak
$g$-twisted modules. Under $C_2$-cofiniteness, these conditions are
equivalent to $g$-rationality and $g$-regularity. Finally, for simple
self-dual $g$-regular $V$ with $A_g(V)\ne0$, we prove that
$C_2$-cofiniteness is equivalent to $g^{-1}$-regularity.
\end{abstract}

\section{Introduction}

\label{sec:introduction}

Rationality, regularity, and $C_2$-cofiniteness are central conditions
in the representation theory of vertex operator algebras. Rationality
concerns complete reducibility of admissible modules, whereas regularity
requires every weak module to be a direct sum of irreducible ordinary
modules. The $C_2$-cofiniteness condition \cite{Zhu} is
expressed by the finite dimensionality of a quotient of the algebra
itself. The relations among these conditions have been studied
extensively. Regularity implies $C_2$-cofiniteness \cite{Li1}.
For vertex operator algebras of CFT type, regularity is equivalent
to rationality together with $C_2$-cofiniteness \cite{ABD}. Subsequently,
regularity was characterized in terms of complete reducibility of $\mathbb Z$-graded weak
modules \cite{DY}. These results connect semisimplicity of module
categories with finiteness properties of the underlying algebra.

The corresponding questions for twisted modules involve additional
difficulties. Let $g$ be an automorphism of finite order $T$ of a vertex
operator algebra $V$, and put $\Gamma=\frac1T\mathbb Z$. The theory
developed in \cite{DLMtw} provides the twisted Zhu
algebra $A_g(V)$ and the basic correspondence between its representations
and admissible $g$-twisted modules. However, an arbitrary weak twisted
module need not have a compatible lower bounded grading or a nonzero
lowest weight vector. Moreover, taking contragredients transforms \(g\)-twisted modules into \(g^{-1}\)-twisted modules, while \(V\) is naturally an untwisted module over itself. Thus a
cofiniteness statement for twisted modules does not immediately give
$C_2$-cofiniteness of $V$. In this paper, we investigate twisted regularity and cofiniteness using contragredient constructions, spanning sets, and graded covers. Our main spanning and complete reducibility results do not require the CFT type assumption.

Our first result generalizes the connection between regularity and module cofiniteness established in \cite{Li1} by relating \(g\)-regularity to the cofiniteness of ordinary \(g^{-1}\)-twisted modules. We prove that if $V$ is $g$-regular,
then every ordinary $g^{-1}$-twisted module $W$ satisfies
$\dim W/C_n(W)<\infty$ for every $n\ge2$. The proof constructs a weak $g$-twisted
module $D(W)$ inside the full dual $W^*$, containing the restricted
dual $W'$. Regularity forces $D(W)=W'$, while the dual of each quotient
$W/C_n(W)$ embeds in $D(W)$. Finite dimensionality then follows from
the finite-dimensional weight spaces of $W$.

Spanning sets provide a useful approach to cofiniteness.
The spanning theorems in \cite{GN,Buhl} give explicit descriptions
of modules over $C_2$-cofinite vertex operator algebras.
The decreasing filtration method yields difference-one spanning
sets for lower truncated graded vertex algebras \cite{Li2}.
In the twisted setting, finitely generated weak twisted modules
over $C_2$-cofinite vertex operator algebras of CFT type are shown
to be $C_n$-cofinite in \cite{Tan}, while the relation between
decreasing filtrations and twisted $C_n$-spaces is established
in \cite{CS}. Building on these results, we prove two spanning
theorems: one starts from quotient representatives for a
lower bounded graded twisted module, and the other starts from
a cyclic generator of an arbitrary weak twisted module over
a $C_2$-cofinite vertex operator algebra.

First, let $W$ be a lower bounded compatibly graded weak $g$-twisted
module for a lower truncated graded vertex algebra. Given graded
representative spaces $U$ and $M$ with $U$ also $g$-stable, such that
$V=U+C_2(V)$ and $W=M+C_2(W)$, we show that $W$ is spanned by words
$u^{(1)}_{m_1}\cdots u^{(s)}_{m_s}w$ with $u^{(i)}\in U$, $w\in M$,
and strictly increasing admissible indices
$m_1<\cdots<m_s<-1$. This result requires no cofiniteness assumption
and gives a twisted counterpart of the quotient representative
spanning method in \cite{Li2}.

Second, suppose that $V=\bigoplus_{h\ge t}V_h$ is $C_2$-cofinite,
where $t\le0$. Choose a finite set $X$ of homogeneous $g$-eigenvectors
representing $V/C_{3-t}(V)$. For every cyclic weak $g$-twisted module
$W$ generated by $w$, we obtain the spanning set
\[
 x^{(1)}_{m_1}\cdots x^{(k)}_{m_k}w,
 \qquad x^{(i)}\in X,\qquad m_1<\cdots<m_k\le B,
\]
where $B\in\Gamma$ is a common truncation bound for the action of
$X$ on $w$.  Restricting these distinct
indices to the finite interval $[1-n,B]\cap\Gamma$ gives explicit
finite-dimensional representatives for $W/C_n(W)$. Consequently,
every finitely generated weak $g$-twisted module is $C_n$-cofinite
for all $n\ge2$, without the CFT type hypothesis on $V$.

We next give a twisted analogue of the complete reducibility
characterization in \cite{DY}. Using a Laurent polynomial construction, we realize every weak $g$-twisted module as a quotient of a $\Gamma$-graded weak $g$-twisted module.
Using this graded cover, we prove that the following conditions are
equivalent: every weak $g$-twisted module is completely reducible;
every $\Gamma$-graded weak $g$-twisted module is completely reducible
as a weak module; and the category of $\Gamma$-graded weak
$g$-twisted modules  is semisimple.
These conditions also imply semisimplicity of $L(0)$ on every weak
$g$-twisted module. When \(V\) is \(C_2\)-cofinite, the cyclic spanning theorem provides the lower bounds and finite-dimensional weight spaces required to prove that these conditions are equivalent to \(g\)-regularity.
In particular, under the same $C_2$-cofiniteness assumption, the implication from \(g\)-rationality to \(g\)-regularity in \cite{Y} holds without the CFT type assumption.

We also study the relationship between $g$-regularity,
$g^{-1}$-regularity, and $C_2$-cofiniteness of $V$. Suppose that
$V$ is simple, self-dual, $g$-regular and
$A_g(V)\ne0$. Then
\[
 V\text{ is }C_2\text{-cofinite}
 \quad\Longleftrightarrow\quad
 V\text{ is }g^{-1}\text{-regular}.
\]
The implication from twisted regularity to cofiniteness combines
our module cofiniteness theorem with the symmetries of twisted
intertwining operators \cite{Huang1} and the cofiniteness estimate
for their surjective products in \cite{Huang3}. We also give a
lowest weight criterion for $g$-regularity under $g$-rationality.

In this paper, we present two counterexamples. The first is
a nonsimple, nonrational vertex operator algebra of CFT type
for which $L(0)$ acts semisimply on every weak module. The second is a $g$-regular vertex
operator algebra that is not $C_2$-cofinite; in this example,
$g$-regularity holds vacuously because there are no nonzero
weak $g$-twisted modules. Our results leave open the question
of whether $g$-regularity and $g^{-1}$-regularity are
equivalent in general.

The paper is organized as follows. Section~\ref{sec:prelim} recalls
the definitions and basic results. Section~\ref{sec:dual} proves cofiniteness of ordinary \(g^{-1}\)-twisted modules under the assumption of \(g\)-regularity.
Sections~\ref{sec:filtration} and~\ref{sec:cyclic} establish the two
spanning theorems. Section~\ref{sec:graded} studies complete
reducibility and regularity, and the final section treats
lowest-weight criteria and cofiniteness of the algebra.

\section{Preliminaries}\label{sec:prelim}
Unless otherwise stated, $V=\bigoplus_{h\ge t}V_h$ is a vertex operator algebra  with $t\in\Z$, and $g\in\Aut(V)$ has finite order $T$.
 Since $\one\in V_0$, we may take $t\le0$. Set
\[
 \Gamma=\tfrac1T\Z,\qquad \Gamma_{\ge0}=\tfrac1T\Z_{\ge0}.
\]
We use the convention
\[
 V^r=\{v\in V:gv=e^{2\pi i r/T}v\},\quad
 V=\bigoplus_{r=0}^{T-1}V^r,\qquad
 Y_W(v,z)=\sum_{m\in r/T+\Z}v_mz^{-m-1}\quad(v\in V^r).
\]
The elements of $r/T+\Z$ are called \emph{admissible indices}
for $v$. For homogeneous
 $v$, put
\[
 \deg(v_m)=\wt v-m-1,
\]
so that $[L(0),v_m]=\deg(v_m)v_m$.
A weak twisted module is understood to satisfy lower truncation,
 the vacuum axiom, and the twisted Jacobi identity, with no grading
 requirement. We shall repeatedly use the component form of the twisted Jacobi identity:
\begin{align}
 \sum_{j\ge0}\binom pj(a_{\ell+j}b)_{p+q-j}
 &=\sum_{j\ge0}(-1)^j\binom\ell j
 \bigl(a_{p+\ell-j}b_{q+j}-(-1)^\ell b_{q+\ell-j}a_{p+j}\bigr).
 \label{eq:borch}
\end{align}
Here $\ell\in\Z$, and $p,q$ are admissible indices for the
 eigenvectors $a,b$. Each sum is finite on a fixed vector. In
 particular,
\begin{equation}\label{eq-comm}
 [a_p,b_q]=\sum_{j\ge0}\binom pj(a_jb)_{p+q-j}.
 \end{equation}
The $L(-1)$-derivative property gives
\begin{equation}
 (L(-1)^kv)_m=(-1)^k m(m-1)\cdots(m-k+1)v_{m-k}.
 \label{eq:translation}
\end{equation}

Let $M$ be a weak $g$-twisted $V$-module and $w\in M$. Then the weak $g$-twisted $V$-submodule of $M$ generated by $w$ is \begin{equation}\label{subm-gen}\operatorname{span}_\C \{u_nw\mid u\in V, n\in\Gamma\}\qquad ({\rm see}\ \cite{DLMtw,DM3,Li3}).\end{equation}
\begin{definition}\label{de-g-twi-mod}
A weak $g$-twisted module $M$ is $\Gamma$-graded if it has a
 decomposition $M=\bigoplus_{s\in\Gamma}M(s)$ satisfying
\[
 v_mM(s)\subseteq M(s+\wt v-m-1).
\]
It is admissible if it is $\Gamma_{\ge0}$-graded.
 An ordinary twisted module has semisimple $L(0)$, finite-dimensional
 weight spaces, and lower bounded weights in each $\Gamma$-coset.
\end{definition}
\begin{definition}Let $V$ be a VOA.
\begin{itemize}
\item[(1)] A weak $g$-twisted $V$-module is completely reducible if it is a direct sum
 of irreducible weak $g$-twisted $V$-modules.

 \item [(2)]
  $V$ is called $g$-rational
 if every admissible $g$-twisted module is a direct sum of irreducible
 admissible $g$-twisted  $V$-modules.

 \item[(3)] $V$ is called  $g$-regular if every weak $g$-twisted module
 is a direct sum of irreducible ordinary $g$-twisted $V$-modules.

 \end{itemize}
\end{definition}

Let $W$ be a weak $g$-twisted $V$-module.
For every integer $ n\ge2$, define
\begin{equation}
 C_n(W)=\Span\{v_{r/T-n}w:v\in V^r,\ w\in W,\ 0\le r<T\}.
 \label{eq:Cn}
\end{equation}
We call $W$ $C_n$-cofinite if $\dim W/C_n(W)<\infty$
 \cite{Zhu,Tan,CS}. We impose no positivity restriction on the
weight of $v$ in \eqref{eq:Cn}.  Formula~\eqref{eq:translation} implies
\begin{equation}
 v_{r/T-n-k}W\subseteq C_n(W)\quad(k\in\Z_{\ge0}).
 \label{eq:deep}
\end{equation}
Indeed, the scalar in
 $(L(-1)^kv)_{r/T-n}=\prod_{j=0}^{k-1}(n+j-r/T)v_{r/T-n-k}$
 is nonzero. In particular, every admissible mode $v_m$ with
 $m<1-n$ maps $W$ into $C_n(W)$.

 Let us first recall some results for the untwisted case: $g=\operatorname{id}_V$.

 \begin{theorem}\label{cite-li-abd}
 Let $V$ be a VOA.

\begin{enumerate}
\item[\textup{(1)}]\textup{\cite{Li1}} If $L(0)$ acts semisimply on any weak $V$-module, then every ordinary $V$-module is $C_2$-cofinite. In particular, if $V$ is regular, then $V$ is $C_2$-cofinite.
\item[\textup{(2)}]\textup{\cite{Mi}} If $V$ has no negative weight subspaces, i.e., $V=\oplus_{n\geq0}V_n$, then $V$ is $C_2$-cofinite if and only if every weak module is a direct sum of generalized eigenspaces of $L(0)$.
\item[\textup{(3)}] \textup{\cite{ABD}} If $V$ is of CFT type, then $V$ is regular if and only if $V$ is $C_2$-cofinite and rational.
\item[\textup{(4)}]\textup{\cite{DY}} If $V$ is of CFT type, then the following are equivalent: \textup{(i)} $V$ is regular;
\textup{(ii)} the category of $\Z$-graded weak $V$-modules is semisimple; \textup{(iii)} every $\Z$-graded weak $V$-module
is completely reducible; \textup{(iv)} the category of weak $V$-modules is semisimple.
 \end{enumerate}
 \end{theorem}
For a VOA with no negative weight spaces, it follows from Theorem~\ref{cite-li-abd}\,(1) and  (2)
that the semisimplicity of $L(0)$ on every weak module seems stronger than
$C_2$-cofiniteness. It is therefore natural to ask whether $L(0)$-semisimplicity  also
implies rationality. The following example gives a negative answer
without a simplicity assumption.

\begin{proposition}\label{prop:squarezero}
There is a nonsimple vertex operator algebra of CFT type such that
$L(0)$ acts semisimply  on any weak module, but which is not rational.
\end{proposition}
\begin{proof}
Let $K=\Z\alpha$ with $(\alpha,\alpha)=2$, and set
\[
 W=V_K,\quad U=V_{2K},\quad J=V_{\alpha+2K},\quad
 B=\C[\varepsilon]/(\varepsilon^2).
\]
Regard $B$ as a commutative vertex algebra, with
 $Y_B(a,z)b=ab$ and zero conformal vector. Then
\[
 V=(U\otimes1)\oplus(J\otimes\varepsilon)
\]
is a vertex operator subalgebra of $W\otimes B$ with conformal
 vector $\omega_U\otimes1$. It has central charge one and CFT
 type: $U_0=\C\one$ and $J_0=0$.
 The inclusion $U\hookrightarrow V$ preserves the conformal
 vector. Since the positive definite lattice VOA $U$ is regular
 \cite{DLMreg}, restriction of any weak $V$-module to $U$ shows
 that $L(0)$ acts semisimply.

 Set $I=J\otimes\varepsilon$.
Then  $I$ is an ideal of $V$ whose internal products all vanish. As a result, $U\cong V/I$ can be viewed as a $V$-module via \[
 Y_U^V(a,z)=Y_U(\pi(a),z)\quad{\rm for}\ a\in V,
\] where $
 \pi:V\longrightarrow U\ {\rm is\ defined\ by}\
 \pi(u\otimes1+j\otimes\varepsilon)=u$ for $u\in U$ and $j\in J$. Then
\begin{equation*}
 0\longrightarrow I\longrightarrow V
   \xrightarrow{\pi}U\longrightarrow0
\end{equation*}
is an exact sequence of admissible $V$-modules.  Suppose this sequence splits.
There is then a $V$-module homomorphism $s:U\to V$ such that
$\pi\circ s=\id_U$. Since $s$ commutes with the mode
$(\omega_V)_1=L(0)$, it follows that
\[
 s(\one_U)\in V_0=\C\one_V.
\]
Applying $\pi$ shows that
\begin{equation*}
 s(\one_U)=\one_V.
\end{equation*}
Take $x=e^\alpha\otimes\varepsilon\in I\setminus\{0\}$.
Since $\pi(x)=0$, all modes of $x$ act as zero on the quotient module
$U$. Denote its actions on $U$ and $V$ by $x_n^U$ and $x_n^V$,
respectively. Hence
\[
 0=s(x_{-1}^U\one_U)
   =x_{-1}^Vs(\one_U)
   =x_{-1}^V\one_V
   =x,
\]
a contradiction. Thus the sequence does not  split and therefore $V$ is not rational.
\end{proof}

\section{Cofiniteness of ordinary twisted modules}
\label{sec:dual}
In this section we derive $C_n$-cofiniteness of ordinary
$g^{-1}$-twisted modules from $g$-regularity.

\begin{lemma}\label{lem:dual}
Let $W$ be an ordinary $g$-twisted module. On $W^*=\prod_\lambda W_\lambda^*$, define
\begin{equation}
 \langle Y^*(v,z)f,w\rangle
 =\left\langle f,Y_W\bigl(e^{zL(1)}(-z^{-2})^{L(0)}v,z^{-1}\bigr)w\right\rangle.
 \label{eq:opposite}
\end{equation}
Write $Y^*(v,z)=\sum_{p\in \Gamma}v_p^*z^{-p-1}$  and set
\[
 D(W)=\{f\in W^*:v_p^*f=0\text{ for each }v\in V
             \text{ and all sufficiently large allowed }p\}.
\]
Then $D(W)$ is a weak $g^{-1}$-twisted module and contains
 $W'=\bigoplus_\lambda W_\lambda^*$. If $L(0)$ is semisimple
 on $D(W)$, then $D(W)=W'$.
\end{lemma}
\begin{proof}
For $v\in V_d$  such that  $gv=e^{2\pi i\beta}v$ for some $\beta\in[0,1)$, expansion of \eqref{eq:opposite} gives
\begin{equation}
 \langle v_p^*f,w\rangle
 =(-1)^d\sum_{j\ge0}\frac1{j!}
   \langle f,(L(1)^jv)_{2d-j-p-2}w\rangle,
 \qquad p\in-\beta+\Z.
 \label{eq:dualcoeff}
\end{equation}
 This is the twisted version of the
 construction in \cite{FHL}. The twisted Jacobi identity for these $v_p^*$  holds \cite{LS}.
 In particular the coefficient operators on the full dual satisfy
\[
 [u_p^*,v_q^*]=\sum_{j\ge0}\binom pj(u_jv)^*_{p+q-j}.
\]
For $f\in D(W)$, fix $v$ and an allowed index $q$.
For every homogeneous $g$-eigenvector $u$, the preceding
commutator formula shows that $u_p^*v_q^*f=0$ for all sufficiently
large allowed $p$: both $v_q^*u_p^*f$ and the finitely many terms
on the right vanish. Hence $v_q^*f\in D(W)$, so $D(W)$ is stable
under all coefficient operators of $Y^*$. The vacuum identity follows
directly from \eqref{eq:opposite} and the lower truncation  follows from the definition of $D(W)$.  Thus, $D(W)$ is a weak $g^{-1}$-twisted module, and clearly
$W'\subseteq D(W)$.

Taking $v=\omega$ in \eqref{eq:opposite} gives
\[
  \langle L_{D(W)}(0)f,w\rangle
  =\langle f,L_W(0)w\rangle.
\]
If $L_{D(W)}(0)f=\lambda f$, then for $w\in W_\mu$,
\[
  (\lambda-\mu)\langle f,w\rangle=0.
\]
Thus $f$ vanishes on every weight space other than $W_\lambda$,
and hence belongs to $W'$. If $L(0)$ acts semisimply on $D(W)$,
every element is a finite sum of eigenvectors and therefore lies
in $W'$. Together with $W'\subseteq D(W)$, this gives $D(W)=W'$.
\end{proof}

\begin{theorem}\label{thm:inversecofinite}
If $V$ is $g$-regular, every ordinary $g^{-1}$-twisted module $W$
 is $C_n$-cofinite for every integer $n\ge2$.
\end{theorem}
\begin{proof}
 By $g$-regularity and Lemma~\ref{lem:dual},
 $D(W)=W'$. Fix an integer $n\ge2$ and set $Q=W/C_n(W)$. We identify
the full dual $Q^*$ with the subspace of $W^*$ consisting
of linear functionals that vanish on $C_n(W)$.
 Let $f\in Q^*$, and let $v\in V_d$  be such that  $g^{-1}v=e^{2\pi i\beta}v$ for some $\beta\in[0,1)$.
 Write $p=-\beta+\ell$ ($\ell\in\Z$). The index in
 \eqref{eq:dualcoeff} is
\[
 2d-j-p-2=\beta-n-k_j,\qquad k_j=\ell+j+2-2d-n.
\]
If $\ell\ge2d+n-2$, then $k_j\ge0$ and therefore  $(L(1)^jv)_{2d-j-p-2}w\in C_n(W)$ by \eqref{eq:deep}. Thus, $v_p^*f=0$
 for all sufficiently large allowed $p$, and
\[
 Q^*\subseteq D(W)=W'.
\]
The subspace $C_n(W)$ is $L(0)$-graded, so
 $Q=\bigoplus_\lambda Q_\lambda$ with each $Q_\lambda$ being finite
 dimensional. If $Q$ were infinite dimensional, infinitely many
 $Q_\lambda$ would be nonzero. But then $Q^*$ would not be a subspace of $W^\prime$, a contradiction.
 Hence $Q$ is finite dimensional.
\end{proof}

For $g\ne\operatorname{id}_V$, the adjoint module $V$ belongs to the
untwisted sector, so the preceding theorem does not directly imply
$C_2$-cofiniteness of $V$. In the generality considered here, the
following example shows that $g$-regularity alone does not imply
$C_2$-cofiniteness.

\begin{proposition}\label{prop:vacuous}
Let $U$ be any nonzero vertex operator algebra, set $V=U\oplus U$
 with componentwise products, and let $g(u,v)=(v,u)$.
 Then $g$ is an automorphism of $V$  of order two, every weak $g$-twisted module is zero,
 and $A_g(V)=0$. Consequently, $V$ is $g$-regular. If $U$ is not $C_2$-cofinite, for instance, let $U$ be the Heisenberg VOA, then $V$ is not $C_2$-cofinite either.

\end{proposition}
\begin{proof}
It is clear that $g$ preserves the vacuum vector $(\one_U,\one_U)$  and the conformal vector $(\omega_U,\omega_U)$ of $V$.
 Put $a=(\one_U,-\one_U)$. Then $ga=-a$, $L(-1)a=0$,
 and $a_{-1}a=\one_V$. On a weak $g$-twisted module $M$,
 $Y_M(a,z)=\sum_{m\in1/2+\Z}a_mz^{-m-1}$. Its derivative is
 zero, and $m+1\ne0$ for every allowed $m$. Thus all $a_m=0$.
 In \eqref{eq:borch}, take $b=a$, $\ell=-1$, $p=1/2$, and
 $q=-3/2$. The right hand side is zero; on the left, the only
 nonzero state product is $a_{-1}a=\one_V$, whose mode is
 $\one_{-1}$. Hence the identity operator on the module $M$ is zero.
 The module $M$ is therefore zero. In particular, $V$ is $g$-regular.

It follows from the definition of  $A_g(V)$ \cite{DLMtw,Zhu} that
\[
 a\circ_g a=\operatorname{Res}_z\frac{(1+z)^{-1/2}}zY(a,z)a
 =\one_V.
\]
Thus the class of the unit is zero and $A_g(V)=0$.
 Finally, $C_2(V)=C_2(U)\oplus C_2(U)$, so the corresponding
 quotient is infinite dimensional when $U/C_2(U)$ is.
\end{proof}

\begin{remark}\label{cor:bothcofinite}
 Proposition~\ref{prop:vacuous} gives a
$g$-regular, and hence $g$-rational, VOA $V$ that is not
$C_2$-cofinite and satisfies $A_g(V)=0$. Thus,  in the twisted setting, $g$-rationality does not
imply $C_2$-cofiniteness of the vertex operator algebra. This
contrasts with the conjecture that rationality implies
$C_2$-cofiniteness in the untwisted setting. We also point out that the equality $A_g(V)=0$ differs from \cite[Corollary 4.6]{Huang0}, where it is asserted that $A_g(V)\neq 0$ for general $V$.

\end{remark}

\section{Spanning from quotient representatives}\label{sec:filtration}

In this section, we derive spanning sets with strictly increasing
mode indices from quotient representatives. The proof uses a
decreasing filtration and requires neither $C_2$-cofiniteness
nor the CFT type assumption.

Let $V=\bigoplus_{h\ge t}V_h$ be a lower truncated
$\Z$-graded vertex algebra, and let $g\in\Aut(V)$ be an
automorphism of order $T$ preserving this grading.  Let $W=\bigoplus_{q\in\Gamma_{\ge0}}W(q)$ be a
 compatibly graded weak $g$-twisted module (see Definition \ref{de-g-twi-mod}), and choose graded subspaces
 $U\subseteq V$ and $M\subseteq W$, with $U$ also $g$-stable, such that
\begin{equation}
 V=U+C_2(V),\qquad W=M+C_2(W).
 \label{eq:reps}
\end{equation}
The following result is a twisted counterpart of the
quotient representative spanning method in \cite{Li2} and sharpens \cite[Proposition 6.8]{CS}.
Our hypothesis uses a linear representative space for $V/C_2(V)$;
in \cite[Proposition~4.12]{Li2}, one starts more generally with
algebra generators of that quotient.
\begin{theorem}\label{thm:quotient}
The weak $g$-twisted $V$-module $W$ is spanned by
\begin{equation}
 u^{(1)}_{m_1}\cdots u^{(s)}_{m_s}w,
 \qquad u^{(i)}\in U,\ w\in M,\qquad m_1<\cdots<m_s<-1,
 \label{eq:quotient}
\end{equation}
with homogeneous eigenvectors $u^{(i)}$ and admissible mode indices.
\end{theorem}

For $m\in \Gamma$,  put $\delta(m)=-T(m+1)\in\Z$. Note  that $\delta(m) > 0$ exactly when $m < -1$. Set $F_nW=W$ for $n\le0$.
 For $n\ge1$, let $F_nW$ be spanned by
\[
 a^{(1)}_{p_1}\cdots a^{(\ell)}_{p_\ell}w \ (w\in W),
 \qquad p_i<-1,\qquad \sum_i\delta(p_i)\ge n.
\]
Here the $a^{(i)}$ range over homogeneous $g$-eigenvectors in $V$.
This is a decreasing graded filtration. We refer to $\sum_i\delta(p_i)$ as the {\em increment} of  $a^{(1)}_{p_1}\cdots a^{(\ell)}_{p_\ell}$ and the word $a^{(1)}_{p_1}\cdots a^{(\ell)}_{p_\ell}w$.

\begin{lemma}\label{lem:filter}
Let $a,b$ be $g$-eigenvectors with corresponding admissible indices $p,q$, and let $n\in\mathbb Z$. Then
\begin{align}
 F_1W&=C_2(W),\label{eq:F1}\\
 a_pF_nW&\subseteq F_{n+\delta(p)}W,\label{eq:actionF}\\
 [a_p,b_q]F_nW&\subseteq F_{n+\delta(p)+\delta(q)+T}W.
 \label{eq:commF}
\end{align}
Moreover, for any $g$-eigenvector $c\in C_2(V)$,
\begin{equation}
 c_mF_nW\subseteq F_{n+\delta(m)+T}W.
 \label{eq:C2F}
\end{equation}
\end{lemma}
\begin{proof}
Every generator $a_{r/T-2}w$ of $C_2(W)$ has positive increment
$T-r$, so $C_2(W)\subseteq F_1W$. Conversely, an admissible index
$p<-1$ can be written as $p=-1-k+r/T$ with $k\ge1$. For the linear operator $\mathcal D$ defined by $\mathcal D(a)=a_{-2}\one$, we have
\[
 (\mathcal D^{k-1}a)_{-2+r/T}
 =\left(\prod_{j=2}^{k}(j-r/T)\right)a_{-1-k+r/T}.
\]
The scalar is nonzero, so the leftmost mode of any generating word
of $F_1W$ maps its tail into $C_2(W)$. This proves \eqref{eq:F1}.

If $p<-1$, the definition immediately gives
\begin{equation}\label{eq:actionF:ple-1}
 a_pF_nW\subseteq F_{n+\delta(p)}W.
\end{equation}
For $p\ge-1$, write
$B=b^{(1)}_{p_1}\cdots b^{(\ell)}_{p_\ell}w$, where $p_i<-1$,
and put $D_B=\sum_i\delta(p_i)$. We prove
$a_pB\in F_{D_B+\delta(p)}W$ by induction on $\ell$.
For $\ell=0$, this follows from $\delta(p)\le0$.
For $\ell>0$, put $B=b^{(1)}_{p_1}B'$. Then
\[
 a_pB=b^{(1)}_{p_1}a_pB'
 +\sum_{j\ge0}\binom pj(a_jb^{(1)})_{p+p_1-j}B'.
\]
The first term belongs to $F_{D_B+\delta(p)}W$ by induction
and \eqref{eq:actionF:ple-1}. For each term in the sum, apply
the induction hypothesis if $p+p_1-j\ge-1$, and
\eqref{eq:actionF:ple-1} otherwise. Since
\[
 \delta(p+p_1-j)=\delta(p)+\delta(p_1)+T(j+1),
\]
this term lies in $F_{D_B+\delta(p)+T(j+1)}W$.
This proves \eqref{eq:actionF} for $n>0$; for $n\le0$ it
follows from the same estimate at $n=0$ and the definition
$F_nW=W$. Formula~\eqref{eq:commF} now follows from
\eqref{eq-comm} and \eqref{eq:actionF}.

For \eqref{eq:C2F}, it suffices to take $c=a_{-2}b$ with
$a,b$ homogeneous eigenvectors and choose admissible $p,q$
such that $p+q=m$. Formula~\eqref{eq:borch} gives
\begin{align*}
 (a_{-2}b)_m
 &=\sum_{j\ge0}(j+1)
   \bigl(a_{p-2-j}b_{q+j}-b_{q-2-j}a_{p+j}\bigr)\\
 &\quad-\sum_{j\ge1}\binom pj(a_{j-2}b)_{m-j}.
\end{align*}
Each two mode term has total increment $\delta(m)+T$,
and $\delta(m-j)=\delta(m)+Tj$. Applying \eqref{eq:actionF}
to these terms proves \eqref{eq:C2F}.
\end{proof}

\begin{proposition}\label{prop:layer}
For $n\ge1$, $F_nW/F_{n+1}W$ is spanned by the images of
 \eqref{eq:quotient} with $\sum_i\delta(m_i)=n$.
 For $n=0$, $F_0W/F_1W$ is spanned by the image of $M$.
\end{proposition}
\begin{proof}
For $n=0$, the assertion is $W=M+F_1W$, which follows from
\eqref{eq:reps} and \eqref{eq:F1}. Fix $n\ge1$. A generating
word of $F_nW$ has the form
\[
 A=a^{(1)}_{m_1}\cdots a^{(s)}_{m_s}w,\qquad
 m_i<-1,\qquad D(A):=\sum_i\delta(m_i)\ge n.
\]
If $D(A)>n$, its image in $F_nW/F_{n+1}W$ is zero.
We may therefore assume $D(A)=n$ and put
\[
 S(A)=\sum_i\delta(m_i)^2.
\]
All increments are positive integers, so $S(A)\le n^2$.
We use descending induction on $S(A)$, with $D(A)=n$ fixed.

First, Lemma~\ref{lem:filter} allows us to replace each state
$a^{(i)}$ by homogeneous eigenvector representatives in $U$ and
the tail $w$ by a homogeneous representative in $M$, modulo
$F_{n+1}W$. Indeed, a term involving a state in $C_2(V)$ lies
in $F_{n+T}W$ by \eqref{eq:C2F}, while a term with tail in
$C_2(W)=F_1W$ lies in $F_{n+1}W$. These replacements leave
the indices, and hence $D$ and $S$, unchanged. If $S(A)=n^2$,
there is only one mode and the result follows.

Suppose now that the assertion holds for all larger values of $S$.
By \eqref{eq:commF}, adjacent modes may be interchanged modulo
$F_{n+T}W\subseteq F_{n+1}W$. Arrange the indices in
nondecreasing order. If all the indices are distinct, then this is the desired form and we are done. Otherwise, write $A=P a_mb_mR$ for an adjacent
repeated index $m$, and put $d=\delta(m)>0$. Taking
$\ell=-1$, $p=m+1$, and $q=m$ in \eqref{eq:borch} gives
\begin{equation}\label{eq-expa}
\begin{aligned}
 a_mb_m
 ={}&(a_{-1}b)_{2m+1}
 -\sum_{j\ge1}\bigl(a_{m-j}b_{m+j}+b_{m-j}a_{m+j}\bigr)\\
 &+\sum_{j\ge1}\binom{m+1}{j}(a_{j-1}b)_{2m+1-j}.
\end{aligned}
\end{equation}
We next prove that every term on the right hand side of the formula obtained by multiplying \eqref{eq-expa} on the left by $P$ and on the right by $R$ is of the required form.

Observe that the pair \((D,S)\) for \(P(a_{-1}b)_{2m+1}R\) equals \((n, S(A)+2d^2)\). Hence the induction hypothesis is applicable to \(P(a_{-1}b)_{2m+1}R\). And   the terms $P(a_{j-1}b)_{2m+1-j}R$
have increment $n+Tj$,  so they lie in
$F_{n+Tj}W\subseteq F_{n+1}W$.

It remains to treat the  terms $Pa_{m-j}b_{m+j}R$. The other terms are treated similarly.
If $m+j<-1$, then  the pair \((D,S)\) for  $Pa_{m-j}b_{m+j}R$ is $(n, S(A)+2(Tj)^2)$ and therefore the induction applies.
If $m+j\ge-1$, move the mode with index $m+j$ past all the
modes in $R$ until it acts on the tail. By \eqref{eq:commF}
and \eqref{eq:actionF}, every commutator produced in this
process lies in $F_{n+T}W$. When $m+j=-1$, after absorbing  the $-1$ mode into the tail we see that the corresponding pair is  $(n, S(A)+2d^2)$, so induction
again applies. When $m+j>-1$, removing this mode leaves the total
positive increment
\[
 n-\delta(m+j)>n,
\]
so the term lies in $F_{n+1}W$. This completes the induction.
\end{proof}

\begin{lemma}\label{lem:terminate}
For every $q\in\Gamma_{\ge0}$, there is an integer $L(q)$ such that
 $F_nW\cap W(q)=0$ for $n\ge L(q)$.
\end{lemma}
\begin{proof}
Let  $E_n(W)$ be spanned by
\[
a^{(1)}_{-1-k_1+r_1/T}\cdots
a^{(\ell)}_{-1-k_\ell+r_\ell/T}w
\]
with $k_i\ge0$, $a^{(i)}\in V^{r_i}$, and
$\sum_i(Tk_i-r_i)\ge n$.
Directly from the definitions, we see that
 $F_nW\subseteq E_n(W)$ for $n\ge1$.
 The comparison theorem \cite[Theorem~5.7]{CS} states that
\[
 E_n(W)\subseteq C_N(W)
 \quad\text{if}\quad
 n\ge\max\{1,(N-2)T(T+1)^{2N-3}\},\quad N\ge2.
\]
For homogeneous $a\in V^r$ and $w\in W(b)$, with $b\ge0$,
\[
 \deg_W(a_{r/T-N}w)=\wt a+b+N-r/T-1
 \ge t+N-2+1/T.
\]
Choose $N\ge2$ with $t+N-2+1/T>q$. Then
 $C_N(W)\cap W(q)=0$, giving the assertion.
\end{proof}
\begin{proof}[Proof of Theorem~\ref{thm:quotient}]
Let $K$ be the linear span of the vectors in
\eqref{eq:quotient} with the required strict inequalities. Clearly, $M\subset K$.
Then Proposition~\ref{prop:layer} implies
\begin{equation}\label{eq:one-step}
F_nW=(K\cap F_nW)+F_{n+1}W
\qquad(n\ge0).
\end{equation}
Note that all $F_nW$ for $n\geq0$ and $K$ are $\Gamma_{\ge0}$-graded. It follows from \eqref{eq:one-step} that
\begin{equation}\label{eq:homogeneous-step}
F_nW\cap W(q)
=(K\cap F_nW\cap W(q))+
(F_{n+1}W\cap W(q)).
\end{equation}
Fix $w_0\in W(q)$.
Apply \eqref{eq:homogeneous-step} successively to obtain
\[
w_n=k_n+w_{n+1},\qquad
k_n\in K\cap F_nW\cap W(q),\quad
w_{n+1}\in F_{n+1}W\cap W(q).
\]
Take $L=L(q)$ from Lemma~\ref{lem:terminate}.
After $L$ steps, $w_L=0$, and hence
\[
w_0=k_0+k_1+\cdots+k_{L-1}\in K.
\]
So $W=K$.
\end{proof}

As a special case of Theorem~\ref{thm:quotient} we can recover \cite[Theorem~4.7]{Li2}.
\begin{corollary}\label{cor:Li}
Let $V$ be a lower truncated $\Z$-graded vertex algebra and let
 $U$ be graded with $\one\in U$. Then $V=U+C_2(V)$ if and only
 if $V$ is spanned by
\[
 u^{(1)}_{-n_1}\cdots u^{(s)}_{-n_s}\one,
 \qquad n_1>\cdots>n_s\ge1,\quad u^{(i)}\in U.
\]
\end{corollary}
\begin{proof}
Take $g=1$, $W=V$, and reindex the module grading by
 $W(q)=V_{q+t}$. Applying Theorem~\ref{thm:quotient} with $M=U$
 and using $u=u_{-1}\one$ for the tail yields  the required spanning set.  Conversely, a word whose leftmost index is at most $-2$  belongs to
 $C_2(V)$ and the remaining words  are of the form \(u_{-1}{\bf 1}\in U\). Thus, $V=U+C_2(V)$.
\end{proof}

\section{Cyclic spanning sets}
\label{sec:cyclic}
Section~\ref{sec:filtration} treats lower bounded compatibly graded
weak twisted modules using quotient representatives. We now assume
that $V$ is $C_2$-cofinite and that $W$ is generated by a single
vector, but impose no grading on $W$. For related spanning set
constructions, see \cite{Buhl,GN,Mi,Tan}.

\begin{proposition}\label{thm:cyclic}
Assume $V=\bigoplus_{n\ge t}V_n$ is $C_2$-cofinite,
where $t\in\Z$ and $t\le0$. Put $N=3-t$ and choose a finite set
 $X$ of nonzero homogeneous $g$-eigenvectors such that
 $V=\Span X+C_N(V)$. Let $W$ be a weak $g$-twisted module
 generated by $w$, and choose $B\in\Gamma$ such that $x_mw=0$
 for every $x\in X$ and every admissible $m>B$.
 Then $W$ is spanned by
\begin{equation}
 x^{(1)}_{m_1}\cdots x^{(k)}_{m_k}w,
 \quad x^{(i)}\in X,\qquad m_1<\cdots<m_k\le B.
 \label{eq:cyclic}
\end{equation}

\end{proposition}
\begin{proof}
The set $X$ exists by \cite[Proposition~4.4]{Li2}, because
 $C_N(V)$ is graded and $g$-stable. Finiteness of $X$ and the
 truncation give $B$. Define
\[
 d(a)=\wt a+1-t\ge1.
\]
For $D\ge0$, let $\mathcal F_DW$ be the span of all words
\[
 a^{(1)}_{m_1}\cdots a^{(k)}_{m_k}w,\qquad
 \sum_{i=1}^k d(a^{(i)})\le D,
\]
where the $a^{(i)}$ are arbitrary nonzero homogeneous
$g$-eigenvectors in $V$ and the indices are admissible.
 Set $\mathcal F_{-1}W=0$.
Since $w$ generates $W$ and $d(a)\ge1$, this is an exhaustive
increasing filtration: $W=\bigcup_{D\ge0}\mathcal F_DW$.
 Let $K$ be the span of \eqref{eq:cyclic}. We prove
 $\mathcal F_DW\subseteq K$ by induction on $D\ge0$.
 The case $D=0$ is $\C w\subseteq K$.

Fix $D\ge1$, assume $\mathcal F_{D-1}W\subseteq K$, and consider
 a word of degree $D$. Each state can be replaced by representatives
 in $X$ modulo terms of smaller degree. To justify this, consider
 a nonzero homogeneous summand $a_{-N}b$ in $C_N(V)$,
with $a,b$ homogeneous eigenvectors.
 Take $p=\alpha=r/T$ for $a\in V^r$, $q=m-\alpha$, and
 $\ell=-N$ in \eqref{eq:borch}. For a fixed tail $R$, this gives
\begin{align}
 (a_{-N}b)_mR
 &=\sum_{j\ge0}(-1)^j\binom{-N}{j}
 \bigl(a_{\alpha-N-j}b_{m-\alpha+j}
      -(-1)^N b_{m-\alpha-N-j}a_{\alpha+j}\bigr)R\notag\\
 &\hspace{1em}-\sum_{j\ge1}\binom\alpha j(a_{-N+j}b)_{m-j}R.
 \label{eq:replace}
\end{align}
 For the nonzero states involved,
since $N=3-t$,
\[
 d(a)+d(b)=d(a_{-N}b)-1,\qquad
 d(a_{-N+j}b)=d(a_{-N}b)-j.
\]
After insertion into the original word, every term of
 \eqref{eq:replace} has degree at most $D-1$. Thus all states
 may be replaced by elements of $X$ modulo $K$.

Next, \eqref{eq-comm} permits adjacent modes to be interchanged
 modulo $\mathcal F_{D-1}W$, since
\[
 d(a_jb)=d(a)+d(b)+t-j-2<d(a)+d(b).
\]
We may therefore arrange $m_1\le\cdots\le m_k$.
 If \(m_k>B\), the word vanishes; hence we may assume \(m_k\le B\).

Fix the length $k$ and sum $\sigma=\sum_i m_i$. The set
\[
 \{(m_1,\ldots,m_k)\in\Gamma^k:
 m_1\le\cdots\le m_k\le B,\ \textstyle\sum_i m_i=\sigma\}
\]
is finite: every coordinate lies between $\sigma-(k-1)B$ and $B$.
 If a word with ordered mode indices, degree $D$, length $k$, and sum $\sigma$
 does not lie in $K$, choose such a word maximizing
 $Q=\sum_i m_i^2$. It has adjacent equal indices, say $m_i=m_{i+1}=m$.
 Write the corresponding vectors as $a,b$.
All composite state terms on the right hand side of \eqref{eq-expa} have smaller  degree, because
 $d(a_{j-1}b)=d(a)+d(b)+t-1-j$ for $j\ge0$.
 Every remaining two mode term has the same length and index sum,
 but its square sum has increased by $2j^2$.
 Reordering changes it only by smaller degree terms. If its largest mode index exceeds \(B\), the word vanishes after the modes are reordered; otherwise maximality
 of $Q$ puts it in $K$. The original word is thus in $K$, a
 contradiction. This completes the induction.
\end{proof}

The cyclic spanning theorem yields the following cofiniteness
and grading properties.

\begin{corollary}\label{cor:finite}
Under the assumptions of Proposition~\ref{thm:cyclic}, fix an
integer $n\ge2$ and put
\[
  I_n=\Gamma\cap[1-n,B].
\]
Let $M_n$ be the span of $w$ and the words \eqref{eq:cyclic}
with all $m_i\in I_n$. Then
\[
  W=M_n+C_n(W),\qquad
  \dim M_n\le(1+|X|)^{|I_n|}<\infty.
\]
Consequently, every finitely generated weak $g$-twisted module
is $C_n$-cofinite for every integer $n\ge2$.
Moreover, $W$ admits an admissible $g$-twisted module grading
and decomposes as a direct sum of generalized
$L(0)$-eigenspaces.
\end{corollary}

\begin{proof}
If a spanning word has $m_1<1-n$, its leftmost mode maps
the remaining tail into $C_n(W)$ by \eqref{eq:deep}.
Every other spanning word lies in $M_n$, so
$W=M_n+C_n(W)$.
For each index in $I_n$, we either omit that index or assign
an element of $X$ to it. Since the indices are strictly
increasing, this gives at most $(1+|X|)^{|I_n|}$ words,
including the  word $w$, proving the dimension bound.
A finitely generated module is a sum of finitely many cyclic
submodules, so the cofiniteness assertion follows.

We next prove that $L(0)$ acts locally finitely on $W$.
For $s\in\Gamma$, let $P_s$ be the span of the words
\eqref{eq:cyclic} of total mode degree $s$, including $w$
when $s=0$. A word of length $k$ satisfies
\[
  s=\sum_{i=1}^k
    \bigl(\operatorname{wt}x^{(i)}-m_i-1\bigr)
  \ge k(t-B-1)+\frac{k(k-1)}{2T}.
\]
The right hand side is bounded below and tends to infinity
with $k$. Hence $P_s=0$ for all sufficiently negative $s$,
and $k$ is bounded for fixed $s$. Once the states are fixed,
the index sum is determined by
\[
  \sum_{i=1}^k m_i
  =\sum_{i=1}^k\bigl(\operatorname{wt}x^{(i)}-1\bigr)-s.
\]
Together with $m_i\le B$, this leaves only finitely many
possible index tuples. Since $X$ is finite, each $P_s$
is finite dimensional.

All reductions in the proof of Proposition~\ref{thm:cyclic}
preserve total mode degree. Since $L(0)=\omega_1$ has degree
zero,  for a spanning
word $A$ of $P_s$, applying these reductions to $\omega_1A$  gives $L(0)A\in P_s$.
Thus each $P_s$ is $L(0)$-invariant. As
\[
  W=\sum_{s\in\Gamma}P_s,
\]
every vector belongs to a finite-dimensional
$L(0)$-invariant subspace. Therefore $L(0)$ acts locally
finitely, and
\[
  W=\bigoplus_{\lambda\in\mathbb C}W_{[\lambda]},
\]
where $W_{[\lambda]}$ denotes the generalized eigenspace
with eigenvalue $\lambda$.

To construct an admissible grading, write
\[
  w=\sum_{j=1}^r w_j,\qquad w_j\in W_{[\lambda_j]},
\]
and let $W^{(j)}$ be the weak submodule generated by $w_j$.
Then $W=\sum_{j=1}^r W^{(j)}$. The relation
\[
  [L(0),v_m]=(\operatorname{wt}v-m-1)v_m
\]
shows that a word of total mode degree $s$ applied to $w_j$
lies in $W_{[\lambda_j+s]}$.
Applying Proposition~\ref{thm:cyclic} and the degree estimate
above to each $W^{(j)}$, with a truncation bound chosen
for $w_j$, shows that its generalized weights lie in
$\lambda_j+\Gamma$ and are bounded below within this coset.

Thus only finitely many $\Gamma$-cosets occur among the
generalized weights of $W$, and the weights in each are
bounded below. For each such coset $c$, let $h_c$ be its
lowest occurring generalized weight. Set
\[
  W(q)=\bigoplus_c W_{[h_c+q]},
  \qquad q\in\Gamma_{\ge0},
\]
and set $W(q)=0$ for $q<0$. Then
\[
  W=\bigoplus_{q\in\Gamma_{\ge0}}W(q),
  \qquad
  v_mW(q)\subseteq
  W(q+\operatorname{wt}v-m-1).
\]
Hence this grading makes $W$ an admissible $g$-twisted module.
\end{proof}

\section{Complete reducibility and regularity}\label{sec:graded}
In this section, we prove the equivalences of the remaining three conditions in Theorem \ref{cite-li-abd}\,(4), excluding regularity, for the twisted setting.

For VOAs of CFT type, Theorem~\ref{cite-li-abd}\,(3) identifies
regularity with rationality and $C_2$-cofiniteness. In the twisted
setting, Proposition~\ref{prop:vacuous} shows that regularity alone
does not imply $C_2$-cofiniteness. The following consequence of
Proposition~\ref{thm:cyclic} gives the implication in the other
direction without assuming CFT type, extending
\cite[Corollary~2]{Y}.

\begin{proposition}\label{c2+g-rtgr}
Let $V=\bigoplus_{n\ge t}V_n$, with $t\in\Z$, be a
lower truncated VOA. If $V$ is $C_2$-cofinite and $g$-rational, then $V$ is $g$-regular.

\end{proposition}

We next establish twisted analogues of the three complete reducibility
conditions in Theorem~\ref{cite-li-abd}\,(4). We first need two lemmas.
\begin{lemma}\label{lem:schur}
If $M$ is an irreducible weak $g$-twisted module, then
 $\End_V(M)=\C\operatorname{id}_M$.
\end{lemma}
\begin{proof}
By \eqref{subm-gen}, a nonzero vector generates $M$. Since
 $V$ has countable dimension and all mode indices lie in $\Gamma$,
 $M$ has at most countable dimension. Let $f\in\End_V(M)$. If $f$
 has an eigenvalue $\lambda$, its nonzero eigenspace is a submodule,
 so $f=\lambda\operatorname{id}$.

Suppose $f$ has no eigenvalue. Then every $f-\lambda\operatorname{id}$
 is injective and has nonzero image, hence is invertible. Fix $0\ne w\in M$
 and set $w_\lambda=(f-\lambda\operatorname{id})^{-1}w$.
 If $\sum_{i=1}^m c_iw_{\lambda_i}=0$ for distinct $\lambda_i$,
 multiply by $\prod_i(f-\lambda_i\operatorname{id})$ to get
 $q(f)w=0$, where
\[
 q(x)=\sum_i c_i\prod_{j\ne i}(x-\lambda_j).
\]
If some $c_i\ne0$, then $q(\lambda_i)\ne0$, so $q$ is nonzero.
 Every nonzero polynomial in $f$ is invertible, by factorization over
 $\C$, a contradiction. Thus the uncountable family $w_\lambda$ is
 linearly independent, contradicting countable dimension.
\end{proof}

In general, a weak $g$-twisted $V$-module $M$ need not be \(\Gamma\)-graded. The following lemma gives a looping construction that produces a graded twisted module \(\widetilde M\) from $M$, with $M$ being a quotient of \(\widetilde M\). We refer to \(\widetilde M\) as a {\em graded cover} of $M$.

\begin{lemma}\label{lem:cover}
Every weak $g$-twisted module is a quotient of a $\Gamma$-graded
 weak $g$-twisted module.
\end{lemma}
\begin{proof}
For a weak $g$-twisted module $M$, put
\[
 \widetilde M=M\otimes\C[z^{1/T},z^{-1/T}],\qquad
 \widetilde M(s)=M\otimes z^s.
\]
For homogeneous $v$, define
\[
 \widetilde v_m(w\otimes z^s)
   =(v_mw)\otimes z^{s+\wt v-m-1}.
\]
Lower truncation follows from that of $M$. The vacuum condition holds because the vacuum mode has degree zero. In
 \eqref{eq:borch}, all terms have degree
 $\wt a+\wt b-p-q-\ell-2$. Therefore every term acting on
 $w\otimes z^s$ acquires the same power of $z$, and the Jacobi identity
 follows from the identity on $M$. Thus $\widetilde M$ is a $\Gamma$-graded
 weak twisted module. The map
\[
 \pi:\widetilde M\longrightarrow M,\qquad \pi(w\otimes z^s)=w
\]
is a surjective weak module homomorphism.
\end{proof}

 In the graded category below, morphisms
are required to preserve the grading.
\begin{theorem}\label{thm:complete}
The following conditions are equivalent: \textup{(1)} every weak $g$-twisted $V$-module is completely reducible;
\textup{(2)} every $\Gamma$-graded weak $g$-twisted $V$-module is completely
 reducible;
\textup{(3)} the category of $\Gamma$-graded weak $g$-twisted $V$-modules is semisimple.

Under one of these conditions, $L(0)$ is semisimple on every weak $g$-twisted
 $V$-module, and each irreducible weak $g$-twisted $V$-module has weights in
 a single coset $\lambda+\Gamma$.
\end{theorem}
\begin{proof}
The implication (1)$\Longrightarrow$(2) is immediate. For
 (2)$\Longrightarrow$(1), apply Lemma~\ref{lem:cover} and use the fact
 that any quotient of  a completely reducible module is itself completely reducible.

We first prove semisimplicity of $L(0)$ under (2). By the equivalence between (1) and (2), it suffices to show that $L(0)$ is semisimple on any given irreducible weak $g$-twisted $V$-module $S$.  Choose $0\ne w\in S$, and let $P$ be the submodule
 of $\widetilde S$ generated by $w\otimes1$. It is graded,
 $\pi(P)=S$, and by (2) it is completely reducible. $P$ is a finite direct sum of irreducible weak $g$-twisted modules: its generator has
 finite support in any direct sum decomposition, and those finitely
 many summands contain the entire cyclic module. Thus
\[
 P\cong\bigoplus_{i=1}^a S_i^{\oplus m_i},\qquad
 \End_V(P)\cong\prod_{i=1}^a\operatorname{Mat}_{m_i}(\C),
\]
where $S_i$ are pairwise nonisomorphic irreducible weak $g$-twisted modules and
 Lemma~\ref{lem:schur} gives the second identification.
 Let $D$ be the grading operator, $D|_{P(s)}=s\operatorname{id}$.
 Since $[D,v_m]=[L(0),v_m]$, the operator $H=L(0)-D$ belongs
 to the finite-dimensional algebra $\End_V(P)$, and satisfies a
 nonzero polynomial $p(H)=0$. On $P(s)$ this reads
 $p(L(0)-s)=0$. Every homogeneous vector is consequently
 $L(0)$-locally finite, and so is every vector of $P$ and $S$.
 A nonzero $L(0)$-eigenvector $w_0\in S$ exists. The mode words
 applied to $w_0$ are eigenvectors, and span $S$ by irreducibility.
 Thus, $L(0)$ is semisimple on $S$, with weights in one coset of $\Gamma$.

To prove (2)$\Longrightarrow$(3), let $M$ be a
$\Gamma$-graded weak $g$-twisted module, with grading operator
$D$. The operators $L(0)$ and $D$ are commuting semisimple
operators, so $H=L(0)-D$ is semisimple. Since $H$ commutes with $D$ and every mode,
its eigenspaces are graded weak submodules.
By (2), each is completely reducible. On the eigenspace
with eigenvalue $h$, we have $D=L(0)-h$, so every weak
submodule is $D$-invariant and hence graded. Thus the
decomposition into irreducible weak submodules gives a
decomposition into irreducible graded submodules, proving (3).

For (3)$\Longrightarrow$(2), let $Q$ be an irreducible
graded weak $g$-twisted module. It is generated by any
nonzero homogeneous vector and therefore has countable
dimension. The argument of Lemma~\ref{lem:schur}, applied
to endomorphisms preserving the grading, shows that every
such endomorphism is scalar: its kernel and image are
graded submodules. In particular, the degree zero
$V$-endomorphism $H=L(0)-D$ is scalar, say
$H=h$. Hence $D=L(0)-h$, and every
weak submodule of $Q$ is graded. Thus, $Q$ is irreducible
as a weak module. By (3), every graded weak module is a
direct sum of such modules, proving (2).
\end{proof}

Combining Corollary~\ref{cor:finite} with
Theorem~\ref{thm:complete} gives the following.

\begin{corollary}\label{cor:regular}
If $V$ is $C_2$-cofinite, each of the equivalent conditions
in Theorem~\ref{thm:complete} is equivalent to $g$-regularity.
\end{corollary}

\begin{proof}
 If $V$ is $g$-regular,
then every weak $g$-twisted module is completely reducible,
so the equivalent conditions in Theorem~\ref{thm:complete}
hold.

Conversely, suppose that these conditions hold. It suffices
to show that every irreducible weak $g$-twisted module $S$
is ordinary. By Theorem~\ref{thm:complete}, $L(0)$ acts
semisimply on $S$, and
\[
  S=\bigoplus_{n\in\Gamma}S_{\lambda+n}
\]
for some $\lambda\in\mathbb C$. Choose a nonzero
$L(0)$-eigenvector generating $S$. The proof of
Corollary~\ref{cor:finite}, applied to this generator,
shows that the weights are bounded below within
$\lambda+\Gamma$ and that every weight space is finite
dimensional. Hence, for some lowest weight
$\lambda_0\in\lambda+\Gamma$,
\[
  S=\bigoplus_{n\in\Gamma_{\geq0}}S_{\lambda_0+n},
  \qquad \dim S_{\lambda_0+n}<\infty.
\]
Thus, $S$ is ordinary.
\end{proof}

 Adapting the arguments for $L(0)$-semisimplicity and for
the equivalence $(2)\Longleftrightarrow(3)$ in
Theorem~\ref{thm:complete} to admissible modules,
we obtain the following characterization of twisted rationality.
\begin{corollary}\label{cor:rational}Let $V$ be a VOA.
Then $V$ is $g$-rational if and only if every admissible
 $g$-twisted module is completely reducible as a weak module.
\end{corollary}

\section{\texorpdfstring{$C_2$}{C2}-cofiniteness from twisted regularity}
\label{sec:opposite}

For a weak $g$-twisted module $M$, define
\[
 \Omega(M)=\{w\in M:v_mw=0\text{ whenever }m>\wt v-1\},
\]
where $v$ ranges over homogeneous $g$-eigenvectors and $m$ over
the admissible indices for $v$.
If $M$ is admissible and nonzero, its lowest nonzero graded
component is contained in $\Omega(M)$, so $\Omega(M)\ne0$.
The following example shows that the existence of nonzero
lowest weight vectors does not extend to arbitrary nonzero weak
twisted modules.

\begin{example}\label{ex:heis}
Let $V=M(1)$ be the rank one Heisenberg VOA, with generator
 $a=a_{-1}\one$ of weight one. Define
\begin{equation*}
 \theta^\pm(a_{-n_1}\cdots a_{-n_k}{\bf 1})
 =(\pm1)^k a_{-n_1}\cdots a_{-n_k}{\bf 1}.
\end{equation*}
  These are automorphisms: they are induced
 by the isometries $a\mapsto\pm a$ of the one-dimensional
 Heisenberg space and preserve $\omega=\frac12a_{-1}^2\one$.
 Put
\[
 \rho_+=1,\quad\rho_-=\tfrac12,\qquad
 I_\pm=\rho_\pm+\Z_{\ge0},\qquad
 W^\pm=\C[x_r:r\in I_\pm].
\]
Define, for $r\in I_\pm$,
\[
 a_{-r}f=x_rf,\qquad
 a_rf=r\frac{\partial f}{\partial x_r}+\delta_{r,\rho_\pm}f.
\]
For $W^+$ also put $a_0=0$. These operators satisfy
 $[a_r,a_s]=r\delta_{r+s,0}$ and the restrictedness condition,
 so the Heisenberg construction gives weak $\theta^\pm$-twisted
VOA modules. In fact, both modules are irreducible.
It is important to note that  $a_{\rho_\pm}=\rho_\pm\partial_{x_{\rho_\pm}}+1$
 is injective: the highest power of $x_{\rho_\pm}$ in a nonzero
 polynomial survives with its coefficient unchanged. Since
 $\rho_\pm>0=\wt a-1$, we obtain
\[
 \Om(W^\pm)\subseteq\ker a_{\rho_\pm}=0.
\]
\end{example}

Thus $\Omega(M)$ may be zero for a nonzero weak twisted module.
This obstructs a direct extension of the lowest weight argument
from admissible modules to all weak modules; it does not disprove
equivalence of the two regularities.  We formulate the
general question as follows.

\begin{conjecture}
A VOA $V$ is $g$-regular if and only if  it is $g^{-1}$-regular.
\end{conjecture}

Let $M$ be a weak $g$-twisted module and let $h\in\Aut(V)$.
Define
\[
 Y^{(h)}(v,z)=Y_M(h^{-1}v,z).
\]
Then $(M,Y^{(h)})$ is a weak $hgh^{-1}$-twisted module \cite{DLMtw},
denoted by $M^{(h)}$.

\begin{proposition}\label{prop:conjugate}
If $h=kgk^{-1}$ for $k\in\Aut(V)$, then $V$ is $g$-regular
 if and only if it is $h$-regular.
\end{proposition}
\begin{proof}
For a weak $g$-twisted module $M$, we have a weak $h$-twisted
 module $M^{(k)}$, and the inverse construction uses $k^{-1}$.
 Submodules correspond, and the conformal operators are unchanged
 because $k\omega=\omega$. Thus irreducibility, ordinary grading,
 and complete reducibility are preserved.
\end{proof}

\begin{theorem}\label{thm:lowest}
Assume $V$ is $g$-rational. Then the following are equivalent: \textup{(1)} $V$ is $g$-regular; \textup{(2)} every nonzero weak $g$-twisted module contains a nonzero  admissible submodule; \textup{(3)} every nonzero weak $g$-twisted module $W$ satisfies
 $\Om(W)\ne0$.
\end{theorem}
\begin{proof}
An irreducible ordinary module is admissible after shifting its
grading, so (1) implies (2). A nonzero admissible module has a
lowest nonzero graded component, which lies in its $\Omega$-space.
Thus (2) implies (3).

Assume (3). By $g$-rationality, $A_g(V)$ is finite dimensional
 and semisimple, and every irreducible $g$-twisted $V$-module is ordinary \cite[Theorem~8.1]{DLMtw}.
 The nonzero $A_g(V)$-module $\Om(W)$ contains an irreducible
 submodule $U$. Then there is an irreducible ordinary $g$-twisted $V$-submodule $L(U)$ of $M$ with
  top $U$
 \cite{DLMtw}.
 Thus, every nonzero weak module has an
  irreducible ordinary submodule.

By Zorn's lemma, choose a maximal direct sum $S$ of irreducible ordinary $g$-twisted $V$-submodules of
 $W$. If $W/S\ne0$, it has an irreducible ordinary submodule;
 let $E$ be its inverse image in $W$. The exact sequence
 $0\to S\to E\to E/S\to0$ makes $L(0)$ locally finite on
 $E_1$. Thus, $E$  is an admissible $g$-twisted $V$-module. Applying  $g$-rationality, $E$ is a direct sum of irreducible ordinary $g$-twisted $V$-modules, contradicting the maximality of $W$.
Therefore $S=W$, proving $g$-regularity.

\end{proof}

We finish with a criterion relating  two regularities to
cofiniteness of a VOA.
\begin{theorem}\label{thm:opposite-regularity}
Let $V$ be a simple, self-dual vertex operator algebra, and let
$g$ be an automorphism of finite order. Suppose that $V$ is
$g$-regular and $A_g(V)\ne0$. Then $V$ is $C_2$-cofinite
if and only if it is $g^{-1}$-regular.
\end{theorem}
\begin{proof}
Suppose first that $V$ is $C_2$-cofinite. Since $g$-regularity
implies $g$-rationality, \cite[Theorem~8.1]{DLMtw} gives
$g^{-1}$-rationality. Proposition~\ref{c2+g-rtgr}, applied to
$g^{-1}$, then implies that $V$ is $g^{-1}$-regular.

Conversely, suppose that $V$ is also $g^{-1}$-regular.
Since \(A_g(V)\neq 0\) and $V$ is $g$-rational, by \cite[Theorems 7.2 and 8.1]{DLMtw} there exists a nonzero irreducible ordinary $g$-twisted $V$-module $M$.  Let $M'$ be its
restricted dual and put $N=(M')^{(g^{-1})}$. Then $N$ is an
irreducible ordinary $g^{-1}$-twisted module.

Write $\mathcal V_{W_1\,W_2}^{W_3}$ for the space of twisted
intertwining operators of type
$\bigl(\begin{smallmatrix}W_3\\W_1\,W_2\end{smallmatrix}\bigr)$.
The skew-symmetry and contragredient isomorphisms
 in \cite[Corollaries~5.2 and~6.2]{Huang1},
together with self-duality of $V$, give
\[
 \mathcal V_{V\,M}^{M}
 \cong\mathcal V_{M\,V}^{M}
 \cong\mathcal V_{M\,N}^{V'}
 \cong\mathcal V_{M\,N}^{V}.
\]
Since $0\neq Y_M\in \mathcal V_{V\,M}^{M}$, there exists a nonzero
$\mathcal Y\in\mathcal V_{M\,N}^{V}$. Its coefficient span is
a nonzero $V$-submodule of $V$, by the Jacobi identity for
twisted intertwining operators. Simplicity of $V$ therefore
implies that $\mathcal Y$ is surjective.

We next compare our cofiniteness spaces with those used in
\cite{Huang3}. Following the notation there, put
\[
 V_+=\bigoplus_{j>0}V_j.
\]
For a weak $h$-twisted module $W$, with $h$ of finite order,
denote by $C_2^+(W)$ the space called $C_2(W)$ in
\cite[Definition~3.1]{Huang3}; explicitly,
\[
 C_2^+(W)=\Span\{v_{\alpha-2}w:
 v\in V_+,\ hv=e^{2\pi i\alpha}v,\quad
 0\le\alpha<1,\ w\in W\}.
\]
The superscript $+$ distinguishes this space from
\eqref{eq:Cn}, where vectors of all weights are allowed.

Choose an integer $t\le0$ such that $V_j=0$ for $j<t$, and set
\[
 \ell=1-t,\qquad K=\ell+2=3-t.
\]
For any homogeneous $h$-eigenvector $v\in V_d$ with
$hv=e^{2\pi i\alpha}v$, we have
$L(-1)^\ell v\in V_{d+\ell}\subseteq V_+$, since
$d+\ell\ge1$. Moreover, $L(-1)$ commutes with $h$, and
the derivative property \eqref{eq:translation} gives
\[
 \bigl(L(-1)^\ell v\bigr)_{\alpha-2}
 =\left(\prod_{j=0}^{\ell-1}(2+j-\alpha)\right)
   v_{\alpha-K}.
\]
The scalar is nonzero because $0\le\alpha<1$. Hence
\begin{equation}\label{eq:positive-Cn}
 C_K(W)\subseteq C_2^+(W)\subseteq C_2(W).
\end{equation}

By Theorem~\ref{thm:inversecofinite}, both $M/C_K(M)$ and $N/C_K(N)$
are finite dimensional. Thus \eqref{eq:positive-Cn} implies
that $M/C_2^+(M)$ and $N/C_2^+(N)$ are finite dimensional.
Since $g$ and $g^{-1}$ commute, we may apply
\cite[Theorem~4.1]{Huang3} to the surjective twisted
intertwining operator $\mathcal Y$ with $p=q=2$. We obtain
\begin{align*}
 \dim V/C_2(V)
 &\le \dim V/C_2^+(V)\\
 &\le \bigl(\dim M/C_2^+(M)\bigr)
        \bigl(\dim N/C_2^+(N)\bigr)\\
 &\le \bigl(\dim M/C_K(M)\bigr)
        \bigl(\dim N/C_K(N)\bigr)<\infty.
\end{align*}
Therefore $V$ is $C_2$-cofinite.
\end{proof}

\section*{Acknowledgment}
This work  is supported by the National Natural Science Foundation of China (No. 12271406).

\end{document}